\documentclass[a4paper]{article}
\usepackage{mathptmx}
\usepackage{amscd,amssymb,amsmath,amsthm}

\makeatletter

\renewcommand{\@seccntformat}[1]
{{\csname the#1\endcsname}.\hspace{0.3em}}

\renewcommand{\section}{\@startsection
{section}
{1}
{0mm}
{-1.5\baselineskip}
{\baselineskip}
{\bfseries\normalsize}}

\renewcommand{\subsection}{\@startsection
{subsection}
{2}
{0mm}
{-\baselineskip}
{0.5\baselineskip}
{\normalsize\itshape}}

\renewcommand{\subsubsection}{\@startsection
{subsubsection}
{3}
{0mm}
{-.5\baselineskip}
{-2mm}
{\normalsize\itshape}}

\makeatother

\theoremstyle{plain}
\newtheorem*{theorem*}{Theorem}
\newtheorem{theorem}{Theorem}[section]
\newtheorem{lemma}{Lemma}[section]
\newtheorem{corollary}[theorem]{Corollary}
\newtheorem{prop}[lemma]{Proposition}

\newtheorem*{corollary*}{Corollary}
\newtheorem*{NC}{Nadirashvili's conjecture}

\theoremstyle{definition}
\newtheorem*{defin*}{Definition}
\newtheorem{defin}{Definition}[section]

\theoremstyle{remark}

\newtheorem*{quest*}{Question}

\DeclareMathAlphabet{\matheur}{U}{eur}{m}{n}
\DeclareMathAlphabet{\matheus}{U}{eus}{m}{n}
\DeclareMathAlphabet{\matheuf}{U}{euf}{m}{n}

\numberwithin{equation}{section}

\newcommand{\abs}[1]{\left\lvert#1\right\rvert}
\newcommand{\norm}[1]{\left\lVert#1\right\rVert}
\newcommand{\RE}{\mathfrak{Re}}

\DeclareMathOperator{\dist}{dist}

\begin{document}

\author{Gerasim  Kokarev
\\ {\small\it School of Mathematics, University of Leeds}
\\ {\small\it Leeds, LS2 9JT, United Kingdom}
\\ {\small\it Email: {\tt G.Kokarev@leeds.ac.uk}}
}

\title{On the nodal sets of harmonic functions}
\date{}
\maketitle

\begin{abstract}
\noindent
We consider an optimisation problem for the volume of the nodal set of a harmonic function defined on a unit Euclidean ball, motivated by Nadirashvili's conjecture. We prove the existence of a harmonic function vanishing at the origin whose nodal set minimises the volume among nodal sets of such harmonic functions, and explore applications of the first variation formula to this problem.
\end{abstract}

\medskip
\noindent
{\small

}

%
%
%


\section{Introduction}
\label{intro}

\subsection{Background story}
Let $\mathbb B^{n+1}\subset\mathbb R^{n+1}$ be an open unit ball centred at the origin in the Euclidean space. Consider the space $\mathcal H$ formed by harmonic functions $u$ on $\mathbb B^{n+1}$ such that $u(0)=0$. For a harmonic function $u\in\mathcal H$ by $\Sigma(u)$ we denote its nodal set $u^{-1}(0)$ in the unit ball $\mathbb B^{n+1}$, and by the volume of the nodal set we mean its $n$-dimensional Hausdorff measure.

In 1998 Nadirashvili proposed the following conjecture, stated initially in~\cite{Na98} for $n=2$:

\begin{NC}
There exists a constant $C_n>0$, depending only on the dimension, such that for any harmonic function $u\in\mathcal H$ the volume of its nodal set is at least $C_n$, that is $\mathit{Vol}(\Sigma(u))\geqslant C_n$ for all $u\in\mathcal H$.
\end{NC}

We refer to the survey~\cite{LM} for the discussion of its significance and relationships with the inequalities for the Hausdorff measure of Laplace eigenfunctions. Nadirashvili's conjecture has been settled by Logunov in~\cite{Lo18}. The purpose of this paper is to explore related sharp inequalities for the volume of nodal sets. 

Denote by $\sigma_n$ the infimum of the $n$-dimensional nodal volumes $\mathit{Vol}(\Sigma(u))$, that is
$$
0<\sigma_n=\inf \{\mathit{Vol}(\Sigma(u)): u\in\mathcal H\},
$$
which we call the {\em minimal nodal volume}. The starting point for our discussion is the following folkloric statement, comparing it with the volume $\omega_n$ of a unit $n$-dimensional Euclidean ball, that is the volume of the nodal set of a linear function.
\begin{theorem}
\label{cf:balls}
Depending on the dimension $n$ the following holds:
\begin{itemize}
\item [(i)] If $n=1$, the minimal nodal volume $\sigma_n$ coincides with $\omega_n$. Besides, the length of the nodal set $\Sigma(u)$ equals $\omega_1=2$ for some $u\in\mathcal H$ if and only if $\Sigma(u)$ is a diameter segment in $\mathbb B^2$. 
\item[(ii)] If $n\geqslant 2$, then $\sigma_n<\omega_n$.
\end{itemize}
\end{theorem}

First, note that since any linear function is harmonic, we always have the inequality $\sigma_n\leqslant\omega_n$. 
For harmonic functions $u$ on $\mathbb B^2$, that is when $n=1$, the inequality $\mathit{Vol}(\Sigma(u))\geqslant 2=\omega_1$, and hence the relation $\sigma_1=\omega_1$, is well-known, see the discussion in~\cite{LM}. More precisely, by the classical maximum principle it is straightforward to see that for any $u\in\mathcal H$ its nodal set $\Sigma(u)$ contains two distinct curves joining the origin with the boundary of the unit ball $\mathbb B^2$. Thus, the nodal length is at least two, and the equality occurs when the nodal set consists of two radial segments. Using Cheng's local structure theorem for nodal sets in dimension two, see~\cite{Cheng76,Ko14}, it is then straightforward to conclude that the origin can not be a singular nodal point, and hence, these radial segments have to form a diameter in $\mathbb B^2$.

It is worth noting that apart from linear functions there are many examples of harmonic functions whose nodal set is a diameter, and hence, minimises the nodal volume in $\mathbb B^2$. For example, one can show that the nodal set of any harmonic function of the form
$$
u_\ell(z)=\RE (z+tz^{2\ell+1}),\qquad\text{where}\quad z\in\mathbb B^2,\quad  0<t<\frac{1}{2\ell+1}
$$
is a real parameter, and $\ell\geqslant 1$ is an integer, is the diameter $\RE z=0$. Thus, properties of minimisers of the nodal volume among harmonic functions $u\in\mathcal H$ are more unique to the geometry of nodal sets rather than the harmonic functions defining them.

Concerning the second statement of Theorem~\ref{cf:balls}, one can show that when $n\geqslant 2$ there are deformations of linear functions by quadratic harmonic polynomials that decrease the volume of the nodal set. We refer to Section~\ref{aux:proofs} for explicit examples.

The purpose of this paper is to establish existence and explore properties of volume minimising nodal sets using variational methods. We describe our results in more detail below.

\subsection{Main results and discussion}

Below we always assume that $n\geqslant 2$, that is harmonic functions $u\in\mathcal H$ are defined on the Euclidean ball $\mathbb B^{n+1}$ whose dimension is at least $3$. Our first result is the following theorem, which gives a new take on Nadirashvili's conjecture.
\begin{theorem}
\label{t1} 
There exists a function $u_*\in\mathcal H$  whose nodal set minimises the volume among nodal sets  of all harmonic functions in $\mathcal H$, that is the value $\sigma_n$ is attained at $\Sigma(u_*)$.
\end{theorem}
The proof of Theorem~\ref{t1} uses two main ingredients. The first is a circle of results on the convergence properties of nodal volume measures of harmonic functions, and in particular, a certain volume non-concentration property, which we derive from the nodal volume estimates due to Donnelly and Fefferman~\cite{DF88}, see also~\cite{Han07,LM}. The second is the bound for the doubling index of harmonic functions in terms of the nodal volume, essentially based on the results due to Logunov, Lakshmi Priya, and Sartori~\cite{LPS}.

Theorem~\ref{t1} is a foundation for using variational methods to study the properties of such volume minimising nodal sets. In the spirit of the classical calculus of variations we may say that for a given harmonic function $u\in\mathcal H$ its nodal set is {\em stationary}, or {\em extremal}, for the volume functional under {\em harmonic variations} if for any smooth family of harmonic functions $u_t$ in $\mathcal H$, where $t\in(-\delta,\delta)$, such that $u_0=u$ and the volume of $\Sigma(u_t)$ is a smooth function of $t$, the relation
$$
\left.\frac{d}{dt}\right|_{t=0}\mathit{Vol}(\Sigma(u_t)\cap\mathbb B^{n+1})=0.
$$
holds. In particular, the nodal set of the harmonic function $u_*$ from Theorem~\ref{t1} is stationary in this sense. We postpone the general treatment of the properties of such nodal sets for future work, and confine ourselves here to the following model statement.

\begin{theorem}
\label{t2}
Let $u\in\mathcal H$ be a harmonic function that is defined in a neighbourhood of the closed ball $\bar{\mathbb B}^{n+1}$ such that its nodal set $\Sigma(u)$ does not have singular points in $\bar{\mathbb B}^{n+1}$. In addition, suppose that the nodal set $\Sigma(u)$ meets the boundary of the unit ball transversally. Then $\Sigma(u)$ is stationary under harmonic variations defined in a neighbourhood of $\bar{\mathbb B}^{n+1}$ if and only if it is a free boundary minimal hypersurface in the unit ball.
\end{theorem}
Note that given any real analytic hypersurface, by the Cauchy-Kovalevskaya theorem locally there is no obstruction for it to be the nodal set of a harmonic function. In particular, any piece of such a  hypersurface, suitably scaled and translated, can be represented as the nodal set (even the regular nodal set) of a function $u\in\mathcal H$. Thus, the geometry of stationary nodal sets is expected to be more special, and under extra hypotheses, Theorem~\ref{t2} relates it to the geometry of free boundary minimal hypersurfaces. As a consequence, we obtain a new new variational characterisation of free boundary minimal hypersurfaces that are nodal sets of globally defined harmonic functions on a unit ball $\mathbb B^{n+1}$. It is worth pointing out that unlike the classical variational problem for minimal hypersurfaces, the corresponding problem for nodal sets of harmonic functions is {\em non-local}, and extending the conclusion of Theorem~\ref{t2} to nodal sets with singularities is by no means trivial.

Theorem~\ref{t2} might be viewed as a motivating statement setting certain expectations for the geometry of volume minimising nodal sets, that is the sets that minimise the volume among the nodal sets of harmonic functions in $\mathcal H$. However, as the following statement shows some properties of such nodal sets are likely to be very different from the ones discussed above.
In particular,  such nodal sets never satisfy the regularity hypotheses of Theorem~\ref{t2}.
\begin{corollary}
\label{c3}
Let $u_*\in\mathcal H$  be a harmonic function whose nodal set minimises the volume among nodal sets  of all harmonic functions in $\mathcal H$. Then the nodal set $\Sigma(u_*)$ is not a stationary integral varifold under compactly supported variations in the unit ball $\mathbb B^{n+1}$. In particular, if $\Sigma(u_*)$ does not have singular points in $\mathbb B^{n+1}$, then it is not a minimal hypersurface.
\end{corollary}

Indeed, by standard results in geometric measure theory for a stationary varifold $\Sigma$, corresponding to an $n$-dimensional rectifiable set $\Sigma$ that contains the origin, the function
$$
r\longmapsto\frac{\mathit{Vol}(\Sigma\cap B_r)}{\omega_nr^n},\qquad\text{where}\quad 0<r<1,
$$
and $B_r=r\mathbb B^{n+1}$ is the ball of radius $r$ centred at the origin, is non-increasing. The limit of this quantity as $r\to 0+$ is called the density at the origin, and is known to be at least one for integral stationary varifolds, see~\cite{Al72,LS}. Thus, we conclude that the inequality 
$$
\mathit{Vol}(\Sigma\cap\mathbb B^{n+1})\geqslant\omega_n
$$ 
holds. However, by Theorem~\ref{cf:balls} the volume of $\Sigma(u_*)$ is strictly less than $\omega_n$, and thus, the nodal set of the function $u_*$ can not define a stationary varifold.

\subsection{Organisation of the paper}
The paper is organised in the following way. In Section~\ref{prems} we collect the necessary background material, and explore convergence properties of nodal volume measures corresponding to converging sequences of  harmonic functions. In particular, we recall the nodal volume estimates due to Donnelly and Fefferman~\cite{DF88}, and show that such sequences of nodal volume measures do not concentrate in the interior of a unit ball. We also construct examples of converging sequences of harmonic functions whose nodal volumes concentrate at the boundary, using harmonic version of Runge's approximation. In Section~\ref{main:proof} we present the proof of the main result of the paper, Theorem~\ref{t1}. It also contains the discussion of the key auxiliary ingredient -- the bound for the doubling index via the nodal volume for arbitrary families of harmonic functions, building on the results in~\cite{LPS}. In Section~\ref{cv} we develop basics of the calculus of variations and discuss related applications of the first variation formula for the volume. Here we explicitly construct variations of nodal sets by families of diffeomorphisms corresponding to variations of harmonic functions. In the final section we discuss examples of harmonic functions used to prove part~(ii) of Theorem~\ref{cf:balls}, and prove other auxiliary statements. In particular, we construct explicit harmonic deformations of linear functions decreasing the volume of the nodal set.


\section{Preliminaries}
\label{prems}

\subsection{Notation and basic facts}
Let $\mathbb B^{n+1}\subset\mathbb R^{n+1}$ be a unit ball centred at the origin in the Euclidean space, and let $2\mathbb B^{n+1}$ be a dilated ball of radius two. Throughout the paper we denote by ${\mathcal H_2}$ the space of harmonic functions $u$ defined on  $2{\mathbb B}^{n+1}$ such that $u(0)=0$. For a harmonic function $u\in\mathcal H_2$ its {\em nodal set} $\Sigma(u)$ is the pre-image $u^{-1}(0)$. We define the {\em regular part} of the nodal set as the subset
$$
\Sigma_*(u)=\{x\in\Sigma(u): \nabla u(x)\ne 0\}.
$$
By the Implicit Function Theorem, it is a smooth (even real-analytic) submanifold of dimension $n$. In particular, locally they can be viewed as graphs of smooth functions
\begin{equation}
\label{graph}
\Sigma_*(u)\cap (V\times W)=\{(y,f(y)): y\in V\}
\end{equation}
with respect to an appropriate splitting of the ambient space $\mathbb R^{n+1}\simeq\mathbb R^{n}\times\mathbb R$, where $V\subset\mathbb R^n$ and $W\subset\mathbb R$ are open subsets.

The {\em singular part} of the nodal set is the complement $\Sigma(u)\backslash\Sigma_*(u)$, denoted by $S(u)$. By the dimension reduction principle, see~\cite{LS}, it follows that the Hausdorff dimension of $S(u)$ is at most $n-1$, and hence, it is negligible in the sense of $n$-dimensional Hausdorff measure. In other words, the $n$-dimensional Hausdorff measure of the nodal set $\Sigma(u)$ is completely determined by its restriction to the regular part, that is the volume measure of $\Sigma_*(u)$. It is also known that the singular set $S(u)$ lies in the countable union of $(n-1)$-dimensional analytic submanifolds, and has locally finite $(n-1)$-dimensional Hausdorff measure, see~\cite{Han07,HHoNa99}. For the related results for more general equations we refer to~\cite{HHoNa99,HoNa95,Ko14} and references therein.

Now consider a sequence of harmonic functions $u_i\in\mathcal H$ that converges in the $C^1$-topology locally in $\mathbb B^{n+1}$ to a non-zero harmonic function $u$. A more careful analysis, based on a quantitative version of the Implicit Function Theorem, shows that, making the set $V\times W$ in~\eqref{graph} smaller if necessary, for any sufficiently large $i$ the regular nodal sets of the $u_i$'s also have the graphical form
$$
\Sigma_*(u_i)\cap (V\times W)=\{(y,f_i(y)): y\in V\}.
$$
Besides, the defining functions $f_i$ converge in the $C^1$-topology to $f$, the local defining function in the graphic representation of $\Sigma_*(u)$. This leads us to the following statement.
\begin{prop}
\label{conv}
Let $u_i\in\mathcal H_2$ be a sequence of harmonic functions that converges in the $C^0$-topology locally in $\mathbb B^{n+1}$ to a non-zero harmonic function $u$. Then the nodal sets $\Sigma(u_i)$ converge in the Hausdorff topology locally in $\mathbb B^{n+1}$ to the nodal set of $u$, that is for any compact subset $K\subset\mathbb B^{n+1}$ the limiting relations
\begin{equation}
\label{locH}
\sup_{x\in K\cap\Sigma(u_i)}\dist(x,\Sigma(u))\longrightarrow 0,\quad\text{ and }\quad\sup_{x\in K\cap\Sigma(u)}\dist(x,\Sigma(u_i))\longrightarrow 0,
\end{equation}
hold, as $i\to+\infty$. Moreover, the volume of the nodal sets is lower semicontinuous, that is
$$
\mathit{Vol}(\Sigma(u)\cap\mathbb B^{n+1})\leqslant\lim\inf\mathit{Vol}(\Sigma(u_i)\cap\mathbb B^{n+1}),
$$
as $i\to +\infty$.
\end{prop}
\begin{proof}
First, since $u$ is locally Lipschitz, it is straightforward to see that by $C^0$-convergence on compact subsets, for any compact subset $K\subset\mathbb B^{n+1}$ the Hausdorff limit of $K\cap\Sigma(u_i)$ lies in $K\cap\Sigma(u)$. This immediately implies the first limiting relation in~\eqref{locH}. To demonstrate the second, it is sufficient to show that for a given small $\epsilon>0$ the set $K\cap\Sigma(u)$ lies in the $\epsilon$-neighbourhood of $\Sigma(u_i)$ for a sufficiently large $i$.

To see the latter pick a point $x\in K\cap\Sigma(u)$. Since $u$ has different signs in the adjacent nodal domains, we can find two points $x_+$ and $x_{-}$ in the ball $B_{\epsilon/2}(x)$ such that $u(x_+)>0$ and $u(x_{-})<0$. By the $C^0$-convergence, we also have $u_i(x_+)>0$ and $u_i(x_{-})<0$ for all sufficiently large $i$, and hence, there exist $x_i\in B_{\epsilon/2}(x)$ such that $u_i(x_i)=0$. In particular, we conclude that $x$ lies in the $(\epsilon/2)$-neighbourhood of $\Sigma(u_i)$ for a large $i$, or equivalently, $\dist(x,\Sigma(u_i))<\varepsilon/2$. Moreover, the last inequality yields
$$
\dist(z,\Sigma(u_i))<\varepsilon\qquad\text{for all}\quad z\in B_{\epsilon/2}(x)\cap\Sigma(u).
$$
Thus, covering the compact set $K$ by finitely many balls of radius $\epsilon/2$, we arrive at the desired claim.

To prove the second claim of the proposition, first, note that by elliptic regularity the harmonic functions $u_i$ converge in the $C^1$-topology locally in $\mathbb B^{n+1}$, see~\cite{GT}. Now pick a regular point $x\in\Sigma_*(u)$, and let $B_r(x)$ be a ball such that $\bar B_r(x)\cap\Sigma_*(u)$ does not contain singular points. Taking $r>0$ smaller, if necessary, we may assume that $B_r(x)\cap\Sigma_*(u)$ is a graph, and moreover, so are the nodal sets $B_r(x)\cap\Sigma(u_i)$ for a sufficiently large $i$. The latter follows from a suitable version of the Implicit Function Theorem, which in particular, implies that the graphs $B_r(x)\cap\Sigma(u_i)$ converge in the $C^1$-topology as graphs to $B_r(x)\cap\Sigma_*(u)$. Thus, we conclude that
$$
\mathit{Vol}(B_r(x)\cap\Sigma_*(u))=\lim \mathit{Vol}(B_r(x)\cap\Sigma(u_i)),
$$
as $i\to+\infty$. The same argument for finite unions of small balls shows that for any compact set $K\subset\Sigma_*(u)$ there exists an open subset $V\subset\mathbb B^{n+1}\backslash S(u)$ such that $K\subset V\cap\Sigma_*(u)$ and the relations 
$$
\mathit{Vol}(K\cap\Sigma_*(u))\leqslant\lim \mathit{Vol}(V\cap\Sigma(u_i))\leqslant\lim\inf\mathit{Vol}(\mathbb B^{n+1}\cap\Sigma(u_i))
$$
hold, as $i\to+\infty$. Thus, exhausting the regular nodal set $\Sigma_*(u)$ by such compact subsets, we arrive at the second claim of the proposition.
\end{proof}
Below we explore more subtle phenomena related to the above convergence theorem. We show that, under slightly stronger assumptions, the nodal volume does not concentrate in the singular set in the interior of the unit ball $\mathbb B^{n+1}$, and consequently, the corresponding nodal volume measures converge vaguely in $\mathbb B^{n+1}$. We also show that the nodal volume can concentrate at the boundary of $\mathbb B^{n+1}$, and thus, the vague convergence can not be improved to the weak convergence of measures. Although most of the results discussed below are direct consequences of by now standard properties of harmonic functions and their nodal sets, to our knowledge, they do not appear explicitly anywhere in the literature.

\subsection{Doubling index and no volume concentration in the singular set}
Let $B_r=B_r(x)$ be a ball of radius $r>0$ centred at $x\in\mathbb R^{n+1}$. Recall that for a non-trivial harmonic function $u$ defined on $B_{2r}=B_{2r}(x)$ the {\em doubling index} on $B_r$ is defined by the relation
$$
\mathcal N_u(B_r)=\log_2\left(\frac{\max_{B_{2r}}\abs{u}}{\max_{B_r}\abs{u}}\right).
$$
For example, if $u$ is a harmonic homogeneous polynomial of degree $k$, and $B_r$ is a ball centred at the origin, then it is straightforward to see that $N_u(B_r)=k$. Intuitively the doubling index measures the complexity of the nodal set $\Sigma(u)$ locally; it plays an important role in nodal geometry, see the discussion in~\cite{Han07,LM} and references therein. In particular, by the results in~\cite{DF88, Han07} the following statement holds.
\begin{prop}
\label{DF}
There exists a constant $C=C(n)>1$ that depends on the dimension only such that
$$
\mathit{Vol}(\Sigma(u)\cap\mathbb B^{n+1})\leqslant C\mathcal N_u(\mathbb B^{n+1})
$$
for all harmonic functions $u$ defined on $2\mathbb B^{n+1}$.
\end{prop}
The inequality in Prop.~\ref{DF} is often used in the following rescaled form:
\begin{equation}
\label{DF:r}
\mathit{Vol}(\Sigma(u)\cap B_r)\leqslant C\mathcal N_u(B_r)r^{n},
\end{equation}
where $B_r=B_r(x)$ can be any Euclidean ball of radius $r>0$, and $u$ is a harmonic function defined on $B_{2r}(x)$. 

We proceed with the following {\em almost monotonicity of the doubling index} property, which is very useful in the sequel. We state it in the form close to the one in~\cite{LPS}, see~\cite[Lemma~3.6]{LPS}.
\begin{prop}
\label{am}
For any harmonic function $u$ defined on the neighbourhood of the closed ball $\bar B_{2r}$ and any not necessarily concentric ball $D_{2\rho}\subset B_r$ the inequality
$$
\mathcal N_u(D_\rho)\leqslant C\mathcal N_u(B_r)
$$
holds, where $C=C(n)>1$.
\end{prop}

As an application of the above results, we prove the following {\em no nodal volume concentration} lemma.
\begin{lemma}
\label{nnvc}
Let $u_i\in\mathcal H_2$ be a sequence of harmonic functions that converges in the $C^0$-topology locally in $\mathbb B^{n+1}$ to a non-zero harmonic function $u\in\mathcal H_2$. Then for any compact subset $K$ of the singular nodal set $S(u)\cap\mathbb B^{n+1}$ the following relation holds
$$
\lim_{r\to 0+}\lim_{i\to +\infty}\mathit{Vol}(K^r\cap\Sigma(u_i))=0,
$$
where $K^r$ stands for the $r$-neighbourhood of $K$ in $\mathbb B^{n+1}$. 
\end{lemma}
\begin{proof}
Since the Hausdorff dimension of the singular set $S(u)$ is at most $n-1$, for a given $\epsilon>0$ there exists a collection of balls $\{B_{r_k}\}$ covering $S(u)$ such that
\begin{equation}
\label{rk}
\sum_k r_k^n<\epsilon.
\end{equation}
Since the set $K\subset S(u)$ is compact, we may choose a finite covering of $K$ by such balls $\{ B_{r_k} \}$. In addition, we may assume that the balls $B_{r_k}$ in this covering are so small that the closure of corresponding concentric balls $\bar B_{2r_k}$ lie in $q\mathbb B^{n+1}$ for some $0<q<1$.

Note that for some $\delta>0$ the finite union $\cup_k B_{r_k}$ contains the $r$-neighbourhood $K^r$ for all $0<r<\delta$, and thus, we obtain
$$
\mathit{Vol}(K^r\cap\Sigma(u_i))\leqslant \sum_k\mathit{Vol}(B_{r_k}\cap\Sigma(u_i))\leqslant C\sum_k\mathcal N_{u_i}(B_{r_k})r^n_k, 
$$
where in the last inequality we used relation~\eqref{DF:r}. Since the $u_i$'s converge uniformly to $u$ on the closed balls $\bar B_{2r_k}$, the doubling indices of the $u_i$'s converge to the doubling index of $u$, and we obtain
$$
\sum_k\mathcal N_{u_i}(B_{r_k})r^n_k\leqslant 2\sum_k\mathcal N_{u}(B_{r_k})r^n_k\leqslant 2C\mathcal N_u(q\mathbb B^{n+1})\sum_k r_k^n
$$
 for all sufficiently large $i$, where in the last inequality we used the almost monotonicity of the doubling index, Prop.~\ref{am}. Combining the last relations with inequality~\eqref{rk}, we arrive at the claim of  the lemma.
 \end{proof}

\subsection{On the convergence of nodal volume measures}
Here we continue the discussion of the convergence results above from the point of view of measure theory. First, we recall some notation. Let $\mu$ and $\nu$ be finite non-negative Radon measures on a unit ball $\mathbb B^{n+1}$. Recall that the Levy-Prokhorov metric, or distance, $d_{LP}(\mu,\nu)$ is defined as
$$
\inf\left\{\epsilon>0: \mu(\Omega)\leqslant \nu(\Omega^\epsilon)+\epsilon, \nu(\Omega)\leqslant \mu(\Omega^\epsilon)+\epsilon \text{ for all Borel } \Omega\subset\mathbb B^{n+1}\right\},
$$
where $\Omega^\epsilon$ is an $\epsilon$-neighbourhood of $\Omega$ in $\mathbb B^{n+1}$. Note that for Radon measures one can use only compact subsets $\Omega\subset\mathbb B^{n+1}$ in the definition above. The convergence in this metric is equivalent to the so-called weak$*$ convergence of measures viewed as functionals on the space of continuous bounded functions on $\mathbb B^{n+1}$. Asking for convergence of these functionals on a smaller subspace formed by continuous compactly supported in $\mathbb B^{n+1}$ functions leads to a weaker topology on finite Radon measures, called {\em vague topology}, see~\cite{MS}. It can be metrised in the following way.

Let $(\Omega_\ell)$ be a nested sequence of compact subsets exhausting the unit ball $\mathbb B^{n+1}$, and $(\varphi_\ell)$ a sequence of continuous functions with compact supports in $\mathbb B^{n+1}$ such that
$$
0\leqslant\varphi_\ell\leqslant 1,\qquad\text{and}\qquad\varphi_\ell(x)=1\quad\text{for all}\quad x\in\Omega_\ell.
$$
For a given Radon measure $\mu$ we define $[\mu]_\ell$ as the measure
$$
[\mu]_\ell(A)=\int_A\varphi_\ell d\mu.
$$
It is straightforward to show that the function $d_v(\cdot,\cdot)$ defined by the formula
$$
d_v(\mu,\nu)=\sum_\ell\frac{1}{2^\ell}\min\{1,d_{LP}([\mu]_\ell,[\nu]_\ell)\}
$$
is a metric on the space of finite Radon measures that induces vague topology.

We proceed with the following lemma.
\begin{lemma}
\label{vc}
Let $u_i\in\mathcal H_2$ be a sequence of harmonic functions that converges in the $C^0$-topology locally in $\mathbb B^{n+1}$ to a non-zero harmonic function $u\in\mathcal H_2$. Let $\mu_i$ and $\mu$ be the nodal volume measures of $u_i$ and $u$ in $\mathbb B^{n+1}$ respectively, that is 
$$
\mu_i=\mathit{H}^n\llcorner(\Sigma(u_i)\cap\mathbb B^{n+1})\qquad\text{and}\qquad\mu=H^n\llcorner(\Sigma(u)\cap\mathbb B^{n+1}),
$$
where $H^n$ is the $n$-dimensional Hausdorff measure. Then $\mu_i\to\mu$ in the vague topology.
\end{lemma}
\begin{proof}
Due to the metric description of the vague topology above, for a proof of the lemma it is sufficient to show that for a given non-negative continuous function $\varphi$ with compact support in $\mathbb B^{n+1}$ and a given $\epsilon>0$ the inequality
\begin{equation}
\label{post}
\int\limits_{D\cap\Sigma(u)}\!\!\!\varphi d\mu\leqslant \int\limits_{D^\epsilon\cap\Sigma(u_i)}\!\!\!\varphi d\mu_i+\epsilon
\end{equation}
holds for all compact subset $D\subset\mathbb B^{n+1}$ and all sufficiently large integers $i$, where $D^\epsilon$ is an $\epsilon$-neighbourhood of $D$. Without loss of generality we may assume that $D\subset\Sigma(u)$,  and the $\epsilon$-neighbourhood $D^\epsilon$ lies in $\mathbb B^{n+1}$.

First, we consider the set $K=D\cap S(u)$, where $S(u)$ is the singular nodal set of the limit function $u$. By Lemma~\ref{nnvc} the $n$-dimensional measure of $K^r\cap\Sigma(u_i)$ can be made arbitrarily small for a sufficiently small $r>0$ and a large $i$. Thus, for the fixed continuous function  $\varphi$, we obtain
$$
\int\limits_{K^r\cap\Sigma(u_i)}\!\!\!\varphi d\mu_i<\frac{\epsilon}{3}
$$
for such choices of $r>0$ and $i$. Moreover, we may assume that $r<\epsilon$ so that $K^r\subset D^\epsilon$. Further, since $K^r$ is a neighbourhood of the compact subset $K\subset S(u)$ that has zero $n$-dimensional measure, we may also assume that the volume of $K^r\cap\Sigma(u)$ is so small that
$$
\int\limits_{K^r\cap\Sigma(u)}\!\!\!\varphi d\mu<\frac{\epsilon}{3}.
$$
Now we consider the complement $D\backslash K^r$. It is a compact subset of $\mathbb B^{n+1}$ whose intersection with the nodal set $\Sigma(u)$ consists or regular points only. Following the argument in the proof of Prop.~\ref{conv}, we can cover it by finitely many balls $B_{r_k}$ such that in each ball the nodal set $\Sigma(u)$, as well as the nodal sets $\Sigma(u_i)$ for all sufficiently large $i$, are graphs of $C^1$-smooth functions. Besides, the graphs representing $\Sigma(u_i)$ converge as graphs to $\Sigma(u)$. Thus, we conclude that the inequality
$$
\abs{~\int\limits_{(\cup B_{r_k})\cap\Sigma(u)}\!\!\!\!\!\!\!\varphi d\mu-\int\limits_{(\cup B_{r_k})\cap\Sigma(u_i)}\!\!\!\!\!\!\!\varphi d\mu_i}<\frac{\epsilon}{3}
$$
holds for all sufficiently large $i$. In addition, in the construction above, we may also assume that all $r_k<\epsilon$, and hence, the union of balls $B_{r_k}$ lies in the neighbourhood $D^\epsilon$.

Now denote by $W^r$ the union $K^r\cup(\cup B_{r_k})$. By the discussion above, we obtain
\begin{multline*}
\abs{~\int\limits_{W^r\cap\Sigma(u)}\!\!\!\varphi d\mu-\int\limits_{W^r\cap\Sigma(u_i)}\!\!\!\varphi d\mu_i}\leqslant \int\limits_{K^r\cap\Sigma(u)}\!\!\!\varphi d\mu+\abs{~\int\limits_{(\cup B_{r_k})\cap\Sigma(u)}\varphi d\mu-\int\limits_{(\cup B_{r_k})\cap\Sigma(u_i)}\varphi d\mu_i}\\
+\int\limits_{K^r\cap\Sigma(u_i)}\!\!\!\varphi d\mu_i<\frac{\epsilon}{3}+\frac{\epsilon}{3}+\frac{\epsilon}{3}=\epsilon,
\end{multline*}
where we also used the non-negativity of $\varphi$, $\varphi\geqslant 0$. Further, since by our construction $W^r$ lies in $D^\epsilon$, the last estimate gives
$$
\int\limits_{D\cap\Sigma(u)}\!\!\!\varphi d\mu\leqslant \int\limits_{W^r\cap\Sigma(u)}\!\!\!\varphi d\mu\leqslant
\int\limits_{W^r\cap\Sigma(u_i)}\!\!\!\varphi d\mu_i+\epsilon\\
\leqslant \int\limits_{D^\epsilon\cap\Sigma(u_i)}\!\!\!\varphi d\mu_i+\epsilon
$$
for all sufficiently large $i$. Thus, inequality~\eqref{post} is proved, and we are done.
\end{proof}

For future references we briefly discuss two useful consequences of vague convergence, established in Lemma~\ref{vc}. First, by standard theory it is straightforward to see that the nodal volume measure is upper semicontinuous on compact subsets $K$ in $\mathbb B^{n+1}$, that is
\begin{equation}
\label{vc:comp}
\mu(K)\geqslant\limsup\mu_i(K),
\end{equation}
under the hypotheses of Lemma~\ref{vc}. This property is another way of seeing that the nodal volume does not concentrate on the sets of zero $n$-dimensional Hausdorff measure in the interior of $\mathbb B^{n+1}$ under the $C^0$-convergence of harmonic functions.

Similarly, one can show that the nodal volume is lower semicontinuous  on open subsets in $\mathbb B^{n+1}$, that is
\begin{equation}
\label{vc:open}
\mu(\Omega)\leqslant\liminf\mu_i(\Omega)
\end{equation}
for an open subset $\Omega\subset\mathbb B^{n+1}$, under the hypotheses of Lemma~\ref{vc}. In particular, the second claim of Prop.~\ref{conv} can be viewed as a corollary of Lemma~\ref{vc}. Note that, unlike the traditional convergence in the Levy-Prokhorov metric, the vague convergence of measures does not guarantee the convergence of the total masses $\mu_i(\mathbb B^{n+1})$ to $\mu(\mathbb B^{n+1})$, allowing some amount of measure to escape to the boundary. We discuss this phenomenon for nodal measures of harmonic functions in more detail below.

\subsection{Runge's approximation and volume concentration at the boundary}
The purpose of the remaining part of this section is to discuss the ideas and auxiliary facts used in the proof of the following statement, complementing the circle of results above. 
\begin{prop}
\label{bc}
Let $u\in\mathcal H_2$ be a non-trivial harmonic function. Then for any $\upsilon>0$ there exists a sequence of harmonic functions $(u_i)$, $u_i\in\mathcal H_2$, that converges to $u$ in the $C^0$-topology locally in $\mathbb B^{n+1}$ such that
$$
\mathit{Vol}(\Sigma(u)\cap\mathbb B^{n+1})+\upsilon\leqslant\lim\inf\mathit{Vol}(\Sigma(u_i)\cap\mathbb B^{n+1}),
$$
as $i\to +\infty$.
\end{prop}
This result shows that the concentration of nodal volume at the boundary is a rather natural occurrence for sequences of harmonic functions.  More precisely,  if $(u_i)$ is a sequence of harmonic functions that satisfies the conclusions of Prop.~\ref{bc}, then by relation~\eqref{vc:comp}  it is straightforward to see that for any compact subset $K\subset\mathbb B^{n+1}$ there exist a subsequence $(u_{i_\ell})$ such that the limiting amount of nodal volume contained in the complement $\mathbb B^{n+1}\backslash K$ is at least $\upsilon$, that is
$$
\lim\mathit{Vol}(\Sigma(u_{i_\ell})\cap (\mathbb B^{n+1}\backslash K))\geqslant\upsilon>0.
$$
Since $K\subset\mathbb B^{n+1}$ is arbitrary, at least $\upsilon$ amount of nodal volume from the sequence escapes to the boundary.

The proof of Prop.~\ref{bc} is based on the following version of the Runge approximation theorem for harmonic functions, see~\cite{DP69,G95}.
\begin{prop}
\label{ra}
Let $K\subset\mathbb R^{n+1}$ be a compact subset such that the complement $\mathbb R^{n+1}\backslash K$ is connected. Then any harmonic function $u$ defined on an open neighbourhood of $K$ can be approximated in $K$ by harmonic polynomials.
\end{prop}

We also need the following auxiliary lemma, whose proof appears in Section~\ref{aux:proofs}.
\begin{lemma}
\label{balls}
For a given $\upsilon>0$ there exist positive constants $C=C(n,\upsilon)$ and $\delta=\delta(n,\upsilon)$ such that for any $0<r<\delta$ there exist  a collection of $N=N(r)$ disjoint closed balls in $\mathbb R^{n+1}$ of radius $2r$, $\{\bar B_{2r}(x_i)\}$, satisfying the following properties:
\begin{itemize}
\item [(i)] each ball $\bar B_{2r}(x_i)$ lies in the annulus $\{x: 1-Cr<\abs{x}<1\}$, where $i=1,\ldots,N$;
\item [(ii)] $\omega_n N(r)r^{n}\longrightarrow\upsilon$ as $r\to 0+$, where $\omega_n$ is the volume of a unit Euclidean ball in $\mathbb R^n$.
\end{itemize}
\end{lemma}

\begin{proof}[Proof of Proposition~\ref{bc}]
Start with a sequence $(r_i)$ of positive real numbers converging to zero, and denote by $D_i$ the open ball centred at the origin of radius $1-Cr_i$, where $C$ is the constant from Lemma~\ref{balls}. Now we define harmonic functions $h_i$ on the compact sets
$$
K_i=\bar D_i\cup(\cup_j \bar B_{2r_i}(x_j)),
$$
where $\bar B_{2r_i}(x_j)$ are disjoint closed balls in $\mathbb B^{n+1}\backslash \bar D_i$ that satisfy the conclusions of Lemma~\ref{balls}, and $j=1,\ldots,N(r_i)$. On the ball $D_i$ we set $h_i$ to be the original harmonic function $u$, while on each ball $B_{2r_i}(x_j)$ we set
\begin{equation}
\label{hi}
h_i(x)=\langle v,x-x_j\rangle,
\end{equation}
where $v$ is a fixed unit vector in $\mathbb R^{n+1}$. First, note that the nodal set of $h_i$ on $B_{2r_i}(x_j)$ is the Euclidean ball of codimension one, obtained by intersecting $B_{2r_i}(x_j)$ with an affine subspace passing through $x_j$. Second, relation~\eqref{hi} defines $h_i$ in a small neighbourhood of each ball $B_{2r_i}(x_j)$, and thus, we may assume that these harmonic functions are defined in a neighbourhood of $K_i$.

Since each set $\mathbb R^{n+1}\backslash K_i$ is connected, Proposition~\ref{ra} applies and we may approximate each harmonic function $h_i$ by a harmonic function $u_i$ defined on $\mathbb R^{n+1}$. First, we choose a sequence $(\epsilon_i)$ of positive real numbers such that $N(r_i)\epsilon_i$ converges to zero, and in particular, so does $\epsilon_i$. Now we choose the $u_i$ to be an approximation for $h_i$ on  $K_i$ such that $u_i(0)=0$,
\begin{equation}
\label{approx}
\abs{h_i(x)-u_i(x)}<\epsilon_i\qquad\text{for all}\quad x\in K_i,
\end{equation}
and
\begin{equation}
\label{vol}
\mathit{Vol}(\Sigma(h_i)\cap B_{r_i}(x_j))\leqslant\mathit{Vol}(\Sigma(u_i)\cap B_{r_i}(x_j))+\epsilon_i
\end{equation}
for all $j=1,\ldots, N(r_i)$. Since $h_i$ coincides with the original harmonic function $u$ on $D_i$, from relation~\eqref{approx} we conclude that the harmonic functions $u_i$ converge to $u$ in the $C^0$-topology locally in $\mathbb B^{n+1}$. Note that, since $u(0)=0$, the relation $u_i(0)=0$ can be satisfied by choosing some approximation $v_i$ and subtracting the value $v_i(0)$. Inequality~\eqref{vol} for volumes can be satisfied due to Lemma~\ref{vc}, see also relation~\eqref{vc:open}, and in particular, implies
$$
\omega_nr_i^n-\epsilon_i\leqslant\mathit{Vol}(\Sigma(u_i)\cap B_{r_i}(x_j))
$$
for all $j=1,\ldots, N(r_i)$, where $\omega_n$ is the volume of a unit $n$-dimensional Euclidean ball. Thus, for a given open set $\Omega$ such that $\bar\Omega\subset\mathbb B^{n+1}$ for a sufficiently large $i$ we obtain
\begin{multline*}
\mathit{Vol}(\Sigma(u_i)\cap\Omega)\leqslant \mathit{Vol}(\Sigma(u_i)\cap\mathbb B^{n+1})-\sum_j\mathit{Vol}(\Sigma(u_i)\cap B_{r_i}(x_j))\\
\leqslant \mathit{Vol}(\Sigma(u_i)\cap\mathbb B^{n+1})+N(r_i)\epsilon_i-\omega_nN(r_i)r_i^n.
\end{multline*}
Now by Lemma~\ref{vc}, or rather its consequence~\eqref{vc:open}, we conclude
$$
\mathit{Vol}(\Sigma(u)\cap\Omega)\leqslant \liminf\mathit{Vol}(\Sigma(u_i)\cap\Omega)\leqslant
\liminf \mathit{Vol}(\Sigma(u_i)\cap\mathbb B^{n+1})+0-\upsilon,
$$
where we used that $N(r_i)\epsilon_i$ converges to zero, and $\omega_nN(r_i)r_i^n$ converges to $\upsilon$, see Lemma~\ref{balls}. Exhausting the unit ball $\mathbb B^{n+1}$ by such domains $\Omega$, we finally obtain
$$
\mathit{Vol}(\Sigma(u)\cap\mathbb B^{n+1})+\upsilon\leqslant\liminf \mathit{Vol}(\Sigma(u_i)\cap\mathbb B^{n+1}),
$$
and finish the proof of the proposition.
\end{proof}

\section{Proof of Theorem~\ref{t1}}
\label{main:proof}

\subsection{Bounds for the doubling index}
We start with the discussion of some auxiliary statements used in the proof of Theorem~\ref{t1}.  As always, by $2\mathbb B^{n+1}$ we denote the open ball of radius two centred at the origin in the Euclidean space $\mathbb R^{n+1}$, and by $\mathcal H_2$ the space formed by harmonic functions $u$ defined on  $2{\mathbb B}^{n+1}$ such that $u(0)=0$. More generally, by $q\mathbb B^{n+1}$ we denote the open ball of radius $q>0$ centred at the origin.

The following inequality, due to~\cite{LPS}, plays an important role in the sequel considerations.
\begin{prop}
\label{ind:vol}
Suppose that $n\geqslant 2$. Then for any $0<\delta<1$ there exists a positive constant $c=c(n,\delta)$ such that for any harmonic function $u\in\mathcal H_2$ the inequality
\begin{equation}
\label{ind:vol:eq}
\mathcal N_u((1/4)\mathbb B^{n+1})^{1-\delta}\leqslant c\mathit{Vol}(\Sigma(u)\cap\mathbb B^{n+1})
\end{equation}
holds, where $(1/4)\mathbb B^{n+1}$ is the ball centred at the origin of radius $1/4$.
\end{prop}
Note that, using an elementary argument, one can bound the doubling index $\mathcal N_u((1/4)\mathbb B^{n+1})$ from  below by a positive constant uniformly over $u\in\mathcal H_2$, see~\cite[Appendix~A]{LPS}, and thus, inequality~\eqref{ind:vol:eq} already implies the bound lower bound for the volume. It is also worth mentioning that Proposition~\ref{ind:vol} can be rephrased in the following rescaled form
\begin{equation}
\label{ind:vol:rs}
\mathcal N_u(B_{r/4})^{1-\delta}\leqslant c\mathit{Vol}(\Sigma(u)\cap B_r)/r^{n},
\end{equation}
where $B_r=B_r(x)$ can be any Euclidean ball, $B_{r/4}=B_{r/4}(x)$, and $u$ is harmonic function defined on $B_{2r}(x)$ such that $u(x)=0$.

In applications, it is also useful to consider more general classes of harmonic functions on balls $B_{2r}(x)$, where the condition $u(x)=0$ is dropped, and ask for a possible bound for the doubling index. In the particular case when the intersection $\Sigma(u)\cap B_r(x)$ is empty, that is a given function $u$ does not change sign in $B_r$, the classical Harnack inequality implies the bound on the doubling index
$$
\label{ind:harnack}
\mathcal N_u(B_{r/4})\leqslant C,
$$
where the constant $C=C(n)>1$ depends on the dimension only, see~\cite{GT}.

The following auxiliary lemma gives an implicit bound for the doubling index on small balls for rather general classes of harmonic functions. 
\begin{lemma}
\label{ind:bound}
Suppose that $n\geqslant 2$. Let $\widetilde{\mathcal H}_\upsilon$ be a collection of harmonic functions defined on $2\mathbb B^{n+1}$ such that
$$
\mathit{Vol}(\Sigma(u)\cap\mathbb B^{n+1})\leqslant\upsilon,
$$
where $\upsilon>0$ is a given real number. Then for any $0<q<1$ there exist positive constants $\rho<q/2$ and $c$, depending on $n$, $\upsilon$, and $q$,  such that for any ball $B_{2\rho}(x)\subset q\mathbb B^{n+1}$ the inequality $\mathcal N_u(B_\rho(x))\leqslant c$ holds for all $u\in\widetilde{\mathcal H}_\upsilon$.
\end{lemma}
\begin{proof}
Suppose the contrary, that is for some $0<q<1$ such constants $\rho$ and $c$ do not exist. Then for any sequence $(\rho_\ell)$ there exist sequences $(u_\ell)$ and $(x_\ell)$, where $u_\ell\in\widetilde{\mathcal H}_\upsilon$ and $x_\ell\in q\mathbb B^{n+1}$ such that
\begin{equation}
\label{c}
B_{2\rho_\ell}(x_\ell)\subset q\mathbb B^{n+1}\qquad\text{and}\qquad\mathcal N_{u_\ell}(B_{\rho_\ell}(x_\ell))>\ell
\end{equation}
for all $\ell$. In particular, we may choose the sequence $(\rho_\ell)$ such that $\rho_\ell\to 0+$, and choosing a subsequence, if necessary, we may also assume that $x_\ell\to x\in q\bar{\mathbb B}^{n+1}$. Consider the distances to the nodal sets
$$
d_\ell=\dist(x,\Sigma(u_\ell))\geqslant 0.
$$
There are two possibilities: either there is a subsequence of $\ell_k$  such that $d_{\ell_k}\to 0$, or the distances $d_\ell$ are bounded away from zero, that is $d_\ell\geqslant\epsilon>0$ for all sufficiently large $\ell$. In the latter case we may assume that $\epsilon<1/2$, and see that all functions $u_\ell$ do not change sign in the ball $B_\epsilon(x)$, which also contains the balls $B_{4\rho_\ell}(x_\ell)$ for all sufficiently large $\ell$. Thus, the doubling index $\mathcal N_{u_\ell}(B_{\rho_\ell})$ is uniformly bounded by virtue of Harnack's inequality, which is impossible by the second relation in~\eqref{c}.

Now we consider the former case when $d_{\ell_k}\to 0+$ for a subsequence $(\ell_k)$. For simplicity we use the same notation $(d_\ell)$ for it below. Let $y_\ell$ be a point from the nodal set $\Sigma(u_\ell)$ such that 
$$
d_\ell=\dist (x,y_\ell).
$$
We see that $y_\ell\to x$, and in particular, may assume that $y_\ell\in\mathbb B^{n+1}$.  Moreover, since $x\in q\bar{\mathbb B}^{n+1}$, we may choose $r>0$ such that $B_r(y_\ell)$ is contained in $\mathbb B^{n+1}$ for all large $\ell$. In addition, it is straightforward to see that
\begin{equation}
\label{inc:balls}
B_{2\rho_\ell}(x_\ell)\subset B_{r/4}(y_\ell)
\end{equation}
for all sufficiently large $\ell$. Indeed, the latter is a consequence of the triangle inequality together with the relation
$$
2\rho_\ell+\abs{x_\ell-x}+\abs{x-y_\ell}<\frac{r}{4},
$$
which holds for a sufficiently large $\ell$. Note that, since $y_\ell\in\Sigma(u_\ell)$ and the ball $B_r(y_\ell)$ is contained in $\mathbb B^{n+1}$, by Prop.~\ref{ind:vol} the doubling indices $\mathcal N_{u_\ell}(B_{r/4}(y_\ell))$ are bounded, and by almost monotonicity, Prop.~\ref{am}, together with the inclusion in~\eqref{inc:balls}, so are the doubling indices $\mathcal N_{u_\ell}(B_{\rho_\ell}(x_\ell))$. Thus, we arrive at a contradiction with the second relation in~\eqref{c} again.
\end{proof}

\subsection{Comparing infima of nodal volumes}
Following the notation introduced earlier, by $\sigma_n$ we denote the infimum of the nodal volumes of harmonic  functions $u\in\mathcal H$, that is
$$
\sigma_n=\inf\{\mathit{Vol}(\Sigma(u)\cap\mathbb B^{n+1}): u\in\mathcal H\},
$$
where $\mathcal H$ is the space of harmonic functions defined on a unit ball $\mathbb B^{n+1}$ vanishing at the origin. In practice it is much more convenient to work with harmonic functions defined on the larger ball $2\mathbb B^{n+1}$, and for this reason we also define the quantity 
$$
\sigma_n'=\inf\{\mathit{Vol}(\Sigma(u)\cap\mathbb B^{n+1}): u\in\mathcal H_2\},
$$
where the space $\mathcal H_2$ is formed by harmonic functions on $2\mathbb B^{n+1}$ vanishing at the origin.

The purpose of this part of the section is to show that these quantities coincide. For the convenience of references we state this observation as the following lemma.
\begin{lemma}
\label{infima}
The infima of the nodal volumes in a unit ball $\mathbb B^{n+1}$ over the spaces $\mathcal H$ and $\mathcal H_2$ coincide, that is $\sigma_n=\sigma_n'$ for all $n\geqslant 1$.
\end{lemma}
The proof of this statement uses the following sharpened version of the results discussed in Section~\ref{prems}.
\begin{lemma}
\label{improve}
Let $u$ be a non-zero harmonic function defined on a neighbourhood of the closed ball $R\bar{\mathbb B}^{n+1}$, and let $(u_i)$ be a sequence of harmonic functions on $\mathbb R^{n+1}$ that converge to $u$ uniformly on $R\bar{\mathbb B}^{n+1}$. Suppose that all functions $(u_i)$ and $u$ vanish at the origin. Then the nodal volume measures of $(u_i)$ in the open unit ball $R\mathbb B^{n+1}$ converge to the nodal volume measure of $u$ in $\mathbb B^{n+1}$ in the vague topology. In particular, for any $0<r<R$ the relation
$$
\limsup\mathit{Vol}(\Sigma(u_i)\cap r\bar{\mathbb B}^{n+1})\leqslant\mathit{Vol}(\Sigma(u)\cap r\bar{\mathbb B}^{n+1})
$$
holds.
\end{lemma}
\begin{proof} 
Without loss of generality, by scaling we may assume that $R$ equals one. First, we claim that a version of the conclusion of Lemma~\ref{nnvc} still holds under our hypotheses. More precisely, for any compact subset $K$ of the singular nodal set $S(u)\cap \mathbb B^{n+1}$ the relation 
\begin{equation}
\label{nc2}
\lim_{\delta\to 0+}\lim_{i\to +\infty}\mathit{Vol}(K^\delta\cap\Sigma(u_i))=0
\end{equation}
holds, where $K^\delta$ is the $\delta$-neighbourhood of $K$. For this note that there exists $\rho>0$ such that for any ball $B_\rho(x)\subset \mathbb B^{n+1}$ the closed ball of twice greater radius $\bar{B}_{2\rho}$ still lies in the domain of definition of $u$. In particular, the harmonic function $u$ is defined in a neighbourhood of the closed ball $(1+\rho)\bar{\mathbb B}^{n+1}$. It is straightforward to see that $\max\abs{u}$ on $B_\rho(x)$ is bounded away from zero uniformly over balls $B_\rho(x)\subset\mathbb B^{n+1}$, and hence, the doubling index $\mathcal N_u(B_\rho(x))$ is bounded over such balls as well.

Now to prove relation~\eqref{nc2} we essentially follow the argument in the proof of Lemma~\ref{nnvc}. More precisely, for any compact subset $K$ in $S(u)\cap\mathbb B^{n+1}$, and a given $\epsilon>0$, we choose a finite covering by small balls $\{B_{r_k}(x_k)\}$ such that
$$
\sum_kr_k^n<\epsilon,
$$
the balls $\bar{B}_{2r_k}(x_k)$ are contained in $B_R$, and $2r_k<\rho$. The last condition here ensures that the almost monotonicity property applies, see Prop.~\ref{am}, and we obtain
$$
\mathcal N_u(B_{r_k}(x_k))\leqslant \mathcal N_u(B_\rho(y_k)),
$$
where $B_\rho(y_k)$ is a suitable ball in $\mathbb B^{n+1}$ that contains $B_{2r_k}(x_k)$. Thus, we conclude that  the doubling indices $\mathcal N_u(B_{r_k}(x_k))$ are bounded, and the rest of the argument carries over.

Once the volume concentration in the singular set is ruled out, the vague convergence of the nodal volume measures follows in the same fashion as in the proof of Lemma~\ref{vc}. Finally, the last claim of the lemma is a standard consequence of the vague convergence, see the discussion in Section~\ref{prems}, and in particular, relation~\eqref{vc:comp}.
\end{proof}
\begin{proof}[Proof of Lemma~\ref{infima}]
The inequality $\sigma_n\leqslant\sigma_n'$ is straightforward. Suppose the contrary to the statement of the lemma. Then, $\sigma_n<\sigma_n'$, and hence, there exists a harmonic function $u\in\mathcal H$ such that
$$
\mathit{Vol}(\Sigma(u)\cap\mathbb B^{n+1})+\epsilon<\sigma_n'
$$
for some $\epsilon>0$. Scaling the function $u$, it is straightforward to see that there exists $R>1$ such that the harmonic function 
$$
w(x)=u\left(\frac{x}{2R}\right),\qquad\text{where}\quad x\in (2R)\mathbb B^{n+1},
$$
satisfies the relation
\begin{equation}
\label{aux}
\mathit{Vol}(\Sigma(w)\cap\bar{\mathbb B}^{n+1})+\frac{\epsilon}{2}<\sigma_n'.
\end{equation}
By Prop.~\ref{ra} and Lemma~\ref{improve} we can approximate $w$ on $R\bar{\mathbb B}^{n+1}$ by a  harmonic function $v$ defined on $\mathbb R^{n+1}$ such that
$$
\mathit{Vol}(\Sigma(v)\cap\bar{\mathbb B}^{n+1})\leqslant \mathit{Vol}(\Sigma(w)\cap\bar{\mathbb B}^{n+1})+\frac{\epsilon}{2}.
$$
Since $w(0)=0$, arguing as in the proof of Prop.~\ref{bc}, we may also choose the approximation $v$ such that $v(0)=0$. In other words, the harmonic function $v$ can be viewed as a function in $\mathcal H_2$. Then the left hand-side in the last inequality is at least the value $\sigma_n'$, while by relation~\eqref{aux} the right hand-side is strictly less than $\sigma_n'$, and we arrive at a contradiction.
\end{proof}

\subsection{Main argument}

Equipped with auxiliary Lemmas~\ref{ind:bound} and~\ref{infima}, we now give the proof of Theorem~\ref{t1}. For reader's convenience, we break the main argument into a number of steps below. Throughout the rest of section we assume that $n\geqslant 2$ and use freely the notation introduced earlier.

\medskip
\noindent
{\em Step~1. Initial setup.} Let $(u_i)$ be a sequence of harmonic functions in $\mathcal H_2$ that is minimising for the nodal volume in $\mathbb B^{n+1}$. By Lemma~\ref{infima} we have
\begin{equation}
\label{min}
\sigma_n=\lim\mathit{Vol}(\Sigma(u_i)\cap\mathbb B^{n+1})
\end{equation}
as $i\to +\infty$. Since the multiplication $u\mapsto\lambda u$, where $\lambda>0$, does not affect the nodal set, we may assume that
$$
\max_{(1/4)\bar{\mathbb B}^{n+1}}\abs{\nabla u_i}=1\qquad\text{for all}\quad i,
$$
where $(1/4)\bar{\mathbb B}^{n+1}$ is the closed ball of radius $(1/4)$ centred at the origin. Since $u_i(0)=0$, this normalisation immediately implies that the sequence $(u_i)$ is bounded and equicontinuous on the ball $(1/4)\bar{\mathbb B}^{n+1}$. Thus, by the Arzela-Ascoli theorem there exists a subsequence, also denoted by $(u_i)$, that converges uniformly to a function $u_*$ on $(1/4)\bar{\mathbb B}^{n+1}$.

\begin{lemma}
The limit function $u_*$, defined on $(1/4)\bar{\mathbb B}^{n+1}$, is not identically zero.
\end{lemma}
\begin{proof}
First, by elliptic regularity, we have
\begin{equation}
\label{er}
\max_{(1/4)\bar{\mathbb B}^{n+1}}\abs{\nabla u_i}\leqslant \max_{(1/2){\mathbb B}^{n+1}}\abs{u_i}\leqslant 2^{\mathcal N_i}\max_{(1/4){\mathbb B}^{n+1}}\abs{u_i},
\end{equation}
where $\mathcal N_i$ is the doubling index of $u_i$ on the ball $(1/4)\mathbb B^{n+1}$. Note that, since $(u_i)$ is a minimising sequence for the nodal volume in $\mathbb B^{n+1}$, by Prop.~\ref{ind:vol} the doubling indices $\mathcal N_i$ are bounded above.

Now, since the left hand-side in the relation above equals one by our normalisation, we conclude that the $u_i$'s can not converge to zero uniformly on $(1/4)\bar{\mathbb B}^{n+1}$.
\end{proof}

By uniform convergence together with the mean-value property, it is straightforward to conclude that the limit function $u_*$ is harmonic. Besides, it vanishes at the origin, that is $u_*(0)=0$. Our next aim is to show that  it extends to a harmonic function on the unit ball $\mathbb B^{n+1}$.

\medskip
\noindent
{\em Step~2. Extending the limit function to $\mathbb B^{n+1}$.}
Consider the following quantity
$$
R=\sup\{0<r< 1: (u_i)\text{ is bounded on }r{\mathbb B}^{n+1}\}.
$$
By the uniform convergence on $(1/4){\mathbb B}^{n+1}$, we already know that $R\geqslant 1/4$, and by the bound on the doubling indices, we get $R\geqslant 1/2$. We proceed with the following claim.
\begin{lemma}
Under the hypotheses above, $R=1$, and the sequence $(u_i)$ is bounded on every compact subset in $\mathbb B^{n+1}$. 
\end{lemma}
\begin{proof}
Suppose the contrary, that is $R<1$, and define
$$
q=\frac{1}{3}+\frac{2}{3}R<1.
$$
Recall that the sequence of volumes $\mathit{Vol}(\Sigma(u_i)\cap\mathbb B^{n+1})$ is bounded, say by $\upsilon>\sigma_n$, and let $\rho>0$ be a constant, depending on $\upsilon$ and $q$, that satisfies the conclusion of Lemma~\ref{ind:bound}. Note that by the almost monotonicity property, Prop.~\ref{am}, we may choose $\rho$ to be sufficiently small so that
\begin{equation}
\label{a0}
2\rho<\frac{1}{3}(1-R).
\end{equation}
Further, choose real numbers $\epsilon$ and $r$ such that
$$
\label{a1}
0<\epsilon<\frac{1}{2}\rho\qquad\text{and}\qquad \frac{1}{2}\epsilon<r<\epsilon.
$$
It is straightforward to check that, due to the inequalities for $r$, the following relations hold:
\begin{equation}
\label{a2}
B_r(x)\subset (R-\epsilon+r){\mathbb B}^{n+1}\subset R\mathbb B^{n+1}\qquad\text{ and }\qquad B_{2r}(x)\backslash R\bar{\mathbb B}^{n+1}\ne\varnothing
\end{equation}
for all $x$ such that $\abs{x}=R-\varepsilon$. In addition, due to the choice of $\epsilon$, we see that $2r<\rho$, and thus, by Prop.~\ref{am} we obtain
$$
\mathcal N_i(B_r(x))\leqslant C\mathcal N_i(B_\rho(x))
$$
for all $x$ such that $\abs{x}=R-\varepsilon$, where $\mathcal N_i$ stands for the doubling index of the function $u_i$ on the ball under consideration. Note that, by inequality~\eqref{a0}, for such a point $x$ the ball $B_{2\rho}(x)$ is contained in the ball $q\mathbb B^{n+1}$. Thus, by Lemma~\ref{ind:bound} the doubling indices $\mathcal N_i(B_\rho(x))$ are bounded, and we conclude that so are the doubling indices $\mathcal N_i(B_r(x))$ uniformly in $x$ such that $\abs{x}=R-\varepsilon$. Since by our assumptions the sequence $(u_i)$ is uniformly bounded on the ball 
\begin{equation}
\label{startball}
(R-\epsilon+r){\mathbb B}^{n+1},
\end{equation}
by the first relation in~\eqref{a2}, we conclude that quantities
$$
\max_{B_{2r}(x)}\abs{u_i}\leqslant 2^{\mathcal N_i(B_r(x))}\max_{B_{r}(x)}\abs{u_i}
$$
are bounded uniformly in $x$ such that $\abs{x}=R-\epsilon$. Since the ball
$$
(R-\epsilon+2r){\mathbb B}^{n+1},
$$
can be covered by the ball in~\eqref{startball} and the balls $B_{2r}(x)$, where $\abs{x}=R-\epsilon$, we conclude that the sequence $(u_i)$ is uniformly bounded on it. Note that $R-\epsilon+2r>R$,  and thus, we arrive at a contradiction with the definition of $R$.
\end{proof}

Thus, for any $1/4<r<1$ the sequence $(u_i)$ is uniformly bounded on the ball $r\mathbb B^{n+1}$, and by elliptic regularity so is the sequence of gradients $\abs{\nabla u_i}$ on the ball $q\mathbb B^{n+1}$, where $1/4<q<r$. As above, the Arzela-Ascoli theorem applies, and we conclude that there is a subsequence of $(u_i)$ that converges uniformly on $q\bar{\mathbb B}^{n+1}$ to a harmonic function $u_{q}$. Since on $(1/4)\mathbb B^{n+1}$ the sequence already converges to the harmonic function $u_*$, by unique continuation we conclude that $u_q$ is indeed an extension of $u_*$. Besides, the unique continuation also shows that this extension does not depend on a choice of a subsequence, and for different values $q_1<q_2$ the limit functions $u_{q_1}$ and $u_{q_2}$ coincide on the smaller ball $q_1\mathbb B^{n+1}$.
Since $q<1$ can be chosen arbitrarily, we obtain a genuine harmonic extension of $u_*$, which we also denote by the same symbol, to the unit ball $\mathbb B^{n+1}$.

\medskip
\noindent
{\em Step~3. The volume minimising property.}
Now choose increasing sequences $(q_k)$ and $(r_k)$ converging to one such that
$$
\frac{1}{4}<q_k<r_k<1
$$
for all $k$. Following the discussion above, for $k=1$ we may choose a subsequence $(u_{i})_{i\in J_1}$ of $(u_i)$ converging uniformly to $u_*$ on the ball $q_1\bar{\mathbb B}^{n+1}$. For $k=2$ choose a subsequence $(u_{i})_{i\in J_2}$, where $J_2\subset J_1$, converging uniformly on the ball $q_2\bar{\mathbb B}^{n+1}$. Performing this procedure $k$ times, we obtain a subsequence $(u_i)_{i\in J_k}$, where $J_k\subset J_{k-1}$, that converges uniformly on the ball $q_k\bar{\mathbb B}^{n+1}$ to the harmonic function $u_*$.  Note that these subsequences are nested, and the diagonal subsequence indexed by $J$,
$$
J=\cup_k\{k\text{th integer in } J_k\},
$$
converges to the harmonic function $u_*$ uniformly on compact subsets in $\mathbb B^{n+1}$. Further, as a subsequence of the original sequence $(u_i)$, it is minimising for the nodal volume in $\mathbb B^{n+1}$, and by Prop.~\ref{conv}, we obtain
$$
\sigma_n\leqslant\mathit{Vol}(\Sigma(u_*)\cap\mathbb B^{n+1})\leqslant\liminf_{i\in J}\mathit{Vol}(\Sigma(u_i)\cap\mathbb B^{n+1})=\sigma_n,
$$
where the last equality follows from~\eqref{min}. Thus, the nodal set of $u_*\in\mathcal H$ indeed minimises the volume among nodal sets of harmonic functions in $\mathcal H$.
\qed

\section{Elements of Calculus of Variations}
\label{cv}

\subsection{Variations of nodal sets}
Throughout this section we assume that all harmonic functions $u\in\mathcal H$ under consideration satisfy the hypotheses of Theorem~\ref{t2}. In more detail, we assume that $u$ is defined in a neighbourhood of the closed ball $\bar{\mathbb B}^{n+1}$, and its nodal set does not have singular points in $\bar{\mathbb B}^{n+1}$. The latter, in particular, implies that the nodal set of $u$ does not have singular points in a neighbourhood of the closed ball $\bar{\mathbb B}^{n+1}$, and this property continues to hold for harmonic functions sufficiently close to $u$, see the discussion in Section~\ref{prems}. Thus, we can disregard the singular nodal set completely.

We consider {\em harmonic variations} $(u_t)$ of $u$, that is  smooth in $t\in (-\delta,\delta)$ families of harmonic functions $u_t\in\mathcal H$, such that $u_0=u$ and all $u_t$ are defined on some neighbourhood of the closed ball $\bar{\mathbb B}^{n+1}$. By the Implicit Function Theorem, see the discussion in Section~\ref{prems}, the nodal sets $\Sigma(u_t)$ are locally graphs of functions that depend on $t$ smoothly, and it is straightforward to see that the function
$$
t\longmapsto\mathit{Vol}(\Sigma(u_t)\cap\mathbb B^{n+1})
$$
is smooth as well. In addition, if the nodal set $\Sigma(u)$ meets the boundary of the unit ball transversally, then so do the nodal sets $\Sigma(u_t)$ for a sufficiently small $t$. Thus, the intersections $\Sigma(u_t)\cap\partial\mathbb B^{n+1}$ are smooth $(n-1)$-dimensional submanifolds, which we denote by $\partial\Sigma_t$. They are precisely the boundaries of $\Sigma(u_t)\cap\mathbb B^{n+1}$.

Our next aim is to assign to each such harmonic variation a family of variations of nodal sets. We proceed with the following definition.
\begin{defin}
\label{af:def}
For a given harmonic variation $(u_t)$ with $t\in (-\delta,\delta)$ by the {\em nodal variation} associated with it we mean a smooth family of diffeomorphisms $(\phi_t)$ of a neighbourhood of $\bar{\mathbb B}^{n+1}$ such that $\phi_0$ is the identity map,
$$
\phi_t(\Sigma(u)\cap\mathbb B^{n+1})=\Sigma(u_t)\cap\mathbb B^{n+1},\quad\text{and}\quad
\phi_t(\partial\Sigma_0)=\partial\Sigma_t
$$
 for all $t\in (-\delta,\delta)$.
\end{defin}
For the sequel we need the existence of such associated nodal variations. It is provided by the following lemma.
\begin{lemma}
\label{nv}
Under the hypotheses above, let $(u_t)$ be a harmonic variation of $u$ defined in the neighbourhood of $\bar{\mathbb B}^{n+1}$, where $t\in (-\delta,\delta)$. Then there exists a nodal variation $\phi_t$, defined maybe on a smaller interval $(-\delta',\delta')$, that is associated with $(u_t)$ for $t\in (-\delta',\delta')$. Moreover, it can be chosen such that the initial velocity vector field $X$ and harmonic function $h$, defined by relations
$$
X=\left.\frac{d}{dt}\right|_{t=0}\!\!\!\!\!\phi_t\quad\text{and}\quad h=\left.\frac{d}{dt}\right|_{t=0}\!\!\!\!\! u_t,
$$
satisfy the identity
\begin{equation}
\label{X:rel}
h(x)+\nabla u(x)\cdot X(x)=0\qquad\text{for all}\quad x\in\Sigma(u)\cap\bar{\mathbb B}^{n+1},
\end{equation}
and $X$ is tangent to the unit sphere $\partial\mathbb B^{n+1}$.
\end{lemma}
\begin{proof}
We start with describing simplifying assumptions. First, we can choose an open neighbourhood $U\subset\mathbb R^{n+1}$ of $\Sigma(u)\cap\bar{\mathbb B}^{n+1}$ such that $u$ does not have critical points in $U$. Since the nodal set $\Sigma(u)$ meets the unit sphere $\partial\mathbb B^{n+1}$ transversally, choosing $U$ smaller, if can assume that the vector field $\bar{\nabla}u$, defined on $U\cap\partial\mathbb B^{n+1}$ by applying the orthogonal projection onto the tangent space $T_x\partial\mathbb B^{n+1}$ to the vector $\nabla u(x)$, does not vanish. Now choosing $\delta>0$ smaller, if necessary, we can assume that all harmonic functions $u_t$ for $t\in (-\delta,\delta)$ satisfy the same properties. In more detail, we can assume that all nodal sets $\Sigma(u_t)\cap\bar{\mathbb B}^{n+1}$ lie in $U$, the harmonic functions $u_t$ do not have critical points in $U$, and the vector fields $\bar{\nabla} u_t$ do not vanish on $U\cap\partial\mathbb B^{n+1}$.

We define the desired family of diffeomorphisms $(\phi_t)$ as the flow to a certain non-autonomous vector field $Z_t$, defined in a neighbourhood of $\bar{\mathbb B}^{n+1}$. To describe the construction, first, we define a vector field $X^N_t$ on $U$ by setting
$$
X^N_t=-\frac{1}{\abs{\nabla u_t}}h_tN_t,\qquad\text{where}\quad h_t=\frac{d}{dt}u_t,
$$
and $N_t=\nabla u_t/\abs{\nabla u_t}$. Note that $X^N_t$ is orthogonal to each nodal set $\Sigma(u_t)$, and satisfies the relation
\begin{equation}
\label{XN}
h_t(x)+\nabla u_t(x)\cdot X_t^N(x)=0\qquad\text{for all}\quad x\in U.
\end{equation}
Further, on the piece $U\cap\partial\mathbb B^{n+1}$ of the unit sphere we can also consider the vector field $X_t^b$, defined by the similar formula
$$
X^b_t=-\frac{1}{\abs{\bar{\nabla} u_t}}h_t\bar N_t,\qquad\text{where}\quad \bar N_t=\frac{\bar{\nabla} u_t}{\abs{\bar{\nabla} u_t}}
$$
and $t\in(-\delta,\delta)$. Note that $X^b_t$ is tangent to the unit sphere, and is orthogonal to the boundary $\partial\Sigma_t$. A brief computation shows that the values of $X^N_t$ on the unit sphere are the $N$-components of $X^b_t$, that is
$$
X^N_t=(X^b_t\cdot N)N,
$$ 
and we define a new vector field $X^T_t$ by setting
$$
X^T_t(x)=X^b_t(x)-X^N_t(x),\qquad\text{where}\quad x\in U\cap\partial\mathbb B^{n+1},
$$
and $t\in(-\delta,\delta)$. Note that $X^T_t$ is tangent to the nodal set $\Sigma(u_t)$ at the boundary points, and it can be extended to a vector field on $U$ that is tangent to $\Sigma(u_t)$ everywhere. More precisely, we can extend $X^T_t$ to a neighbourhood of the boundary by parallel transport in $\mathbb R^{n+1}$ in radial directions, and applying the orthogonal projection onto the orthogonal complement to $\nabla u_t$. Further, multiplying it by a smooth cut-off function supported in a neighbourhood of the unit sphere, we can extend it to $U$. The result is a vector field $X^T_t$ that is smooth in $(t,x)$ and is orthogonal to $\nabla u_t$. The last property, in particular, guarantees that the vector field 
$$
X_t=X^N_t+X^T_t
$$
satisfies the relation 
\begin{equation}
\label{Xt}
h_t(x)+\nabla u_t(x)\cdot X_t(x)=0
\end{equation}
for all $t\in(-\delta,\delta)$ and $x\in U$. Note also that on $U\cap\partial{\mathbb B}^{n+1}$ it coincides with the vector field $X^b_t$, and in particular, is tangent to the unit sphere. Now choose a smaller neighbourhood $V$ of the nodal set such that
$$
\Sigma(u)\cap\bar{\mathbb B}^{n+1}\subset V\subset \bar V\subset U,
$$
and a smooth function $\varphi$ that is supported in $U$ and equals one on $V$. Finally, define the new vector field $Z_t$ on $\mathbb R^{n+1}$ by setting it to be $\varphi X_t$. It satisfies relation~\eqref{Xt} on $V$, and choosing a new $\delta'<\delta$, we may assume that the nodal sets $\Sigma(u_t)$ lie in $V$ for all $t\in(-\delta',\delta')$.

Now we define the family of diffemorphisms $(\phi_t)$ as the flow for the non-autonomous vector field $Z_t$, that is we set $\phi_t(p)$ to be the solution to the differential equation
$$
\frac{d}{dt}\phi_t(p)=Z_t(\phi_t(p)),\qquad \phi_0(p)=p.
$$
It is defined for all $p\in\mathbb R^{n+1}$ and $t\in(-\delta',\delta')$. Since the vector field $Z_t$ is tangent to the unit sphere, the flow $\phi_t$ preserves $\partial\mathbb B^{n+1}$, and maps the closed ball $\bar{\mathbb B}^{n+1}$ to itself. Now making $\delta'>0$ smaller, if necessary, we may assume that for any $x\in \Sigma(u)\cap\bar{\mathbb B}^{n+1}$ the image $\phi_t(x)$ lies in $V$. Since in this set the vector field $Z_t$ coincides with $X_t$, by relation~\eqref{Xt} we obtain
$$
\frac{d}{dt}(u_t(\phi_t(x)))=h_t(\phi_t(x))+\nabla u_t(\phi_t(x))\cdot X_t(\phi_t(x))=0
$$
for all $t\in(-\delta',\delta')$ and $x\in  \Sigma(u)\cap\bar{\mathbb B}^{n+1}$. Thus, the function $u_t(\phi_t(x))$ equals zero identically for these values of $t$ and $x$, and we  conclude that the image of $\Sigma(u)\cap\bar{\mathbb B}^{n+1}$ under the diffeomorphism $\phi_t$ lies in the nodal set $\Sigma(u_t)\cap\bar{\mathbb B}^{n+1}$. Changing the initial condition and reversing time, a similar argument gives the opposite inclusion, and we obtain 
$$
\phi_t(\Sigma(u)\cap\bar{\mathbb B}^{n+1})=\Sigma(u_t)\cap\bar{\mathbb B}^{n+1}.
$$
Since the unit sphere is preserved under the flow,  the remaining conditions in Definition~\ref{af:def} can be verified in a straightforward manner. Finally, by setting $X$ to be $Z_t$ at $t=0$, we see that it satisfies the conclusions of the lemma, and finish the proof.
\end{proof}

We end this discussion with recalling the {\em first variation formula}:
$$
\left.\frac{d}{dt}\right|_{t=0}\mathit{Vol}(\phi_t(\Sigma)\cap\mathbb B^{n+1})=\int\limits_{\partial\Sigma}X\cdot\nu dA-\int\limits_{\Sigma}X\cdot HdV,
$$
where $\phi_t:\bar{\mathbb B}^{n+1}\to\bar{\mathbb B}^{n+1}$ is a family of diffeomorphisms,  $X$ is the initial velocity vector field, $H$ is the mean curvature vector to $\Sigma\subset\mathbb B^{n+1}$, whose boundary $\partial\Sigma$ lies in the unit sphere, and $\nu$ is the outward unit vector to the boundary. In particular, if $(\phi_t)$ is the nodal variation associated with $(u_t)$, then we immediately get the formula  
\begin{equation}
\label{fvf}
\left.\frac{d}{dt}\right|_{t=0}\mathit{Vol}(\Sigma(u_t)\cap\mathbb B^{n+1})=\int\limits_{\partial\Sigma_0}X\cdot\nu dA-\!\!\!\int\limits_{\Sigma(u)\cap\mathbb B^{n+1}}X\cdot HdV,
\end{equation}
where the values $X\cdot\nu$ and $X\cdot H$ are uniquely determined by the mean curvature, the initial velocity harmonic function $h$, and $\nabla u$. More precisely, using relation~\eqref{X:rel} it is  straightforward to see that
$$
X\cdot\nu=-\frac{h}{\abs{\bar{\nabla} u}}(\bar N\cdot\nu)\quad\text{and}\quad
X\cdot H=-\frac{h}{\abs{\nabla u}}(N\cdot H),
$$
where $\bar{\nabla}u$ is the orthogonal projection of $\nabla u$ to the tangent space to the unit sphere at boundary points, and $N$ and $\bar N$ are unit normal vectors $\nabla u/\abs{\nabla u}$ and $\bar{\nabla} u/\abs{\bar{\nabla} u}$ respectively.

\subsection{Proof of Theorem~\ref{t2}}
First, let $\Sigma(u)$ be a free boundary minimal hypersurface in the unit ball $\mathbb B^{n+1}$. By Lemma~\ref{nv} for any harmonic variation $(u_t)$ the initial velocity vector field $X$ of the associated nodal variation can be chosen to be tangent to $\partial\mathbb B^{n+1}$, and by the first variation formula, see~\eqref{fvf}, we immediately conclude that $\Sigma(u)$ is stationary.

To prove the converse, suppose that $\Sigma(u)$ is stationary under harmonic variations $(u_t)$, defined in a neighbourhood of the closed ball $\bar{\mathbb B}^{n+1}$. In particular, it is stationary under harmonic variations of the form
$$
u_t=u+th,
$$
where the harmonic function $h\in\mathcal H$ is also defined in a neighbourhood $\bar{\mathbb B}^{n+1}$. Then, by the first variation formula we obtain
\begin{equation}
\label{stat}
0=-\int\limits_{\partial\Sigma_0}\frac{h}{\abs{\bar{\nabla} u}}(\bar N\cdot\nu) dA+\!\!\!\int\limits_{\Sigma(u)\cap\mathbb B^{n+1}} \frac{h}{\abs{\nabla u}}(N\cdot H) dV
\end{equation}
for any such a harmonic function $h$, where $\bar{\nabla}u$ is an orthogonal projection of $\nabla u$ to the tangent space to the unit sphere, and $N$ and $\bar N$ are corresponding unit normal vectors on $\Sigma(u)$ and the boundary $\partial\Sigma_0$ respectively.

We claim that for a proof of the theorem it is sufficient to show that the restrictions of harmonic functions $h\in\mathcal H$, defined in a neighbourhood of $\bar{\mathbb B}^{n+1}$, to $\Sigma(u)$ are dense in the norm
\begin{equation}
\label{norm}
\norm{f}^2=\int\limits_{\partial\Sigma_0}f^2dA+\!\!\!\int\limits_{\Sigma(u)\cap\mathbb B^{n+1}}f^2 dV
\end{equation}
on the space of continuous functions on $\Sigma(u)\cap\bar{\mathbb B}^{n+1}$. Indeed, if this holds, we can approximate by restrictions of such harmonic functions any function that is compactly supported in $\Sigma(u)\cap\mathbb B^{n+1}$, and by relation~\eqref{stat} conclude that the product $N\cdot H$ vanishes on $\Sigma(u)\cap\bar{\mathbb B}^{n+1}$. In other words, the nodal hypersurface $\Sigma(u)\cap\bar{\mathbb B}^{n+1}$ is minimal. Thus, the second term in~\eqref{stat} equals zero, and a similar argument shows that the product $\bar N\cdot\nu$ vanishes on the boundary $\partial\Sigma_0$. Since for any boundary point $x\in\partial\Sigma_0$ the tangent space $T_x\partial\mathbb B^{n+1}$ is spanned by $\bar N$ and the tangent space to the boundary, we conclude that $\nu$ is orthogonal to $\partial\mathbb B^{n+1}$, and thus, $\Sigma(u)$ is a free boundary minimal hypersurface.

Now we explain the approximation statement. First, by standard results a given continuous function $w$ on $\Sigma(u)$ can be approximated in the $C^0$-norm by a real-analytic function $g$ in a neighbourhood of $\Sigma(u)\cap\bar{\mathbb B}^{n+1}$ in $\Sigma(u)$. More precisely, such a function $g$ can be chosen to be the restriction of a suitable polynomial to $\Sigma(u)$, since the nodal hypersurface $\Sigma(u)$ is real-analytic. Next we claim that we can choose a real-analytic function $f$ such that $f(0)=0$ and it approximates $g$ in the norm given by~\eqref{norm}. Indeed, assuming that $g$ is defined on $\Sigma(u)\cap r\mathbb B^{n+1}$ with some $r>1$, we can set
$$
f_k(x)=g(x)-g(0)p_k(x),\quad\text{where}\quad p_k(x)=\frac{1}{r^{2k}}(r^2-\abs{x}^2)^k.
$$
Note that $f_k(0)=0$ and $p_k(x)$ converges to zero for any $x\in r\mathbb B^{n+1}\backslash\{0\}$. By the dominated convergence theorem $f_k$ converges to $g$ in the necessary $L^2$-norm. Thus, as a desired approximation $f$ we can choose $f_k$ with a sufficiently large $k$. Now by the Cauchy-Kovalevskaya theorem we can extend $f$ to a harmonic function $\bar f$ defined in a neighbourhood of the compact set $\Sigma(u)\cap\bar{\mathbb B}^{n+1}$, see~\cite{FJ}. The latter can be viewed as the disjoint union of finitely many connected components, and by the maximum principle each component is a compact hypersurface with boundary in $\partial\mathbb B^{n+1}$. Now a standard topological argument, see~\cite{Hi76}, shows that the complement of $\Sigma(u)\cap\bar{\mathbb B}^{n+1}$ in $\mathbb R^{n+1}$ is connected. Then Prop.~\ref{ra} applies, and we conclude that $\bar f$ can be approximated  in the $C^0$-norm on $\Sigma(u)\cap\bar{\mathbb B}^{n+1}$ by a harmonic function $h$ defined on $\mathbb R^{n+1}$. Since $\bar f(0)=0$, choosing a sufficiently good approximation, we can make it to satisfy $h(0)=0$. Thus, we are done.
\qed

\section{Auxiliary statements and examples}
\label{aux:proofs}
\subsection{Harmonic deformations of linear functions}
Now we exhibit examples used to prove the part~(ii) of Theorem~\ref{cf:balls}. We assume throughout that $n\geqslant 2$ and use coordinates $(x,z)\in\mathbb R^{n+1}$, where $x\in\mathbb R^n$, and $z\in\mathbb R$. Consider the family of functions 
$$
u_\alpha(x,z)=z+\alpha\left(z^2-\frac{\abs{x}^2}{n}\right),
$$
where $\alpha$ is a real parameter. It is straightforward to see that these functions are harmonic on $\mathbb R^{n+1}$ and vanish at the origin. Our next aim is to describe their nodal sets in the unit ball $\mathbb B^{n+1}$.

First, we define the function
$$
f_\alpha(r)=\frac{1}{2\alpha}\left(\sqrt{1+\frac{4}{n}\alpha^2r^2}-1\right),
$$
where $r\geqslant 0$. Note that it is real analytic and odd in $\alpha$, and in particular, $f_0\equiv 0$. Further, by the implicit functions theorem the equation
\begin{equation}
\label{R:def}
R_\alpha^2+f_\alpha^2(R_\alpha)=1
\end{equation}
has a unique solution for any $\alpha\in (-\delta,\delta)$ with some $\delta>0$, real-analytic in $\alpha$, such that $R_0=1$. Below we also assume that $\delta<1$. As the following lemma shows for such $\alpha$ the nodal set of $u_\alpha$ in the unit ball is the surface of revolutions defined by this function $f_\alpha$.
\begin{lemma}
\label{l:a1}
Under the hypotheses above, the nodal set $\Sigma(u_\alpha)\cap\mathbb B^{n+1}$ is a smooth hypersurface of revolution defined by $f_\alpha$, that is the set
$$
\left\{(x,z)\in\mathbb R^{n+1}: 0\leqslant\abs{x}<R_\alpha, ~z=f_\alpha(\abs{x})\right\},
$$
where $R_\alpha$ satisfies equation~\eqref{R:def} and $\alpha\in (-\delta,\delta)$. Moreover, its volume satisfies the asymptotic relation
$$
\frac{1}{\omega_n}\mathit{Vol}(\Sigma(u_\alpha)\cap\mathbb B^{n+1})=1-\frac{n-2}{2n(n+2)}\alpha^2+O(\alpha^4),
$$
as $\alpha\to 0$.
\end{lemma}
\begin{proof}
The nodal set can be found by solving the quadratic equation
$$
\alpha z^2+z-\alpha\frac{\abs{x}^2}{n}=0,
$$
whose negative root is ruled out due to our assumption $\alpha\in (-\delta,\delta)$ with $\delta<1$. The fact that it is a smooth hypersurface is a direct consequence of the Regular Value Theorem. The value $R_\alpha$, defined by equation~\eqref{R:def} for a small $\alpha$, corresponds to the value of $\abs{x}$ at the points where the nodal set meets the boundary of the unit ball. Finally, the volume is computed by the standard formula
$$
\mathit{Vol}(\Sigma(u_\alpha)\cap\mathbb B^{n+1})=n\omega_n\int\limits_0^{R_\alpha}r^{n-1}\sqrt{1+(f'_\alpha(r))^2} dr,
$$
where $f'_\alpha(r)$ denotes the derivative with respect to $r$. To derive the asymptotic formula, we start with the relation
$$
f'_\alpha(r)=\frac{2}{n}\frac{\alpha r}{\sqrt{1+4\alpha^2r^2/n}}=\frac{2}{n}\alpha r + O(\alpha^3),
$$
and by standard asymptotic formulae, obtain
\begin{equation}
\label{f:d}
\sqrt{1+(f'_\alpha(r))^2}=1+\frac{2}{n^2}\alpha^2 r^2 + O(\alpha^4),
\end{equation}
where $\alpha\to 0$. We also need the following relation
\begin{equation}
\label{R:d}
R_\alpha=1-\frac{\alpha^2}{2n^2}+O(\alpha^4),
\end{equation}
which can be obtained by a slightly tedious but elementary computation of the derivatives of $R_\alpha$ at $\alpha=0$, differentiating identity~\eqref{R:def}. Now using relation~\eqref{f:d} together with the formula for the volume, we obtain
\begin{multline*}
\frac{1}{\omega_n}\mathit{Vol}(\Sigma(u_\alpha)\cap\mathbb B^{n+1})=n\int\limits_0^{R_\alpha}\left(r^{n-1}+\frac{2}{n^2}\alpha^2r^{n+1}+O(\alpha^4)\right)dr\\ =R_\alpha^n+\frac{2\alpha^2}{(n+2)n}R_\alpha^{n+2}+O(\alpha^4).
\end{multline*}
Using relation~\eqref{R:d} together with the standard asymptotic relations, we see that the last expression takes the form
\begin{multline*}
1-\frac{\alpha^2}{2n}+O(\alpha^4)+\frac{2\alpha^2}{(n+2)n}\left(1-(n+2)\frac{\alpha^2}{2n^2}+O(\alpha^4)\right)\\
=1-\frac{\alpha^2}{2n}+\frac{2\alpha^2}{(n+2)n}+O(\alpha^4)=1-\frac{n-2}{2n(n+2)}\alpha^2+O(\alpha^4),
\end{multline*}
and thus, arrive at the desired asymptotic formula for the volume.
\end{proof}

Thus, by Lemma~\ref{l:a1} we see that for any $n>2$ and a sufficiently small $\alpha$ the volume of the nodal set $\Sigma(u_\alpha)\cap\mathbb B^{n+1}$ is indeed strictly less than $\omega_n$, the volume of the unit $n$-dimensional Euclidean ball.  To treat the case $n=2$ we can start with the same family of harmonic functions and make computations for a particular value of $\alpha$. More precisely, we set the value $\alpha$ to be equal to one, and consider the harmonic function
$$
u(x,z)=z+\left(z^2-\frac{\abs{x}^2}{n}\right),
$$
where $x\in\mathbb R^2$ and $z\in\mathbb R$. A computation similar to the one above shows that its nodal set in the unit ball is the surface of revolution defined by the function
$$
f(r)=\frac{1}{2}\left(\sqrt{1+2r^2}-1\right),
$$
whose area can be estimated explicitly.

\begin{lemma}
Under the hypotheses above, the nodal set $\Sigma(u)\cap\mathbb B^{3}$ is a smooth surface of revolution defined by $f$, that is the set
\begin{equation}
\label{eq:a2}
\left\{(x,z)\in\mathbb R^{n+1}: 0\leqslant\abs{x}<R, ~z=f(\abs{x})\right\},
\end{equation}
where $R=2\sqrt{2}/3$. Moreover, its area satisfies the relations
$$
\mathit{Area}(\Sigma(u)\cap\mathbb B^3)=2\pi\int\limits_0^R r\sqrt{1+\frac{r^2}{1+2r^2}}dr<\pi.
$$
\end{lemma}
\begin{proof}
The fact that the nodal set is a smooth surface that is given by~\eqref{eq:a2} is verified by the same argument as in the proof of Lemma~\ref{l:a1}. In more detail, the value $\alpha=1$ is still sufficient to rule out the occurence of the negative root in the quadratic equation for $z$ defining the nodal set in $\mathbb B^3$. The value $R$, corresponding to $\abs{x}$ for points where the nodal set meets the boundary of the unit ball, can be found explicitly in this case. As above, the area is given by the formula
$$
\mathit{Area}(\Sigma(u)\cap\mathbb B^3)=2\pi\int\limits_0^R r\sqrt{1+(f'(r))^2}dr
=2\pi\int\limits_0^R r\sqrt{1+\frac{r^2}{1+2r^2}}dr.
$$
Using the inequality 
$$
\sqrt{1+t}<1+\frac{t}{2},\qquad\text{where}\quad t>0,
$$
we can estimate the integral on the right hand-side above to obtain
$$
\mathit{Area}(\Sigma(u)\cap\mathbb B^3)<\pi R^2+\pi\int\limits_0^R\frac{r^3}{1+2r^2}dr.
$$
Further, using the explicit value of $R$, and computing the last integral, one can show that
$$
\frac{1}{\pi}\mathit{Area}(\Sigma(u)\cap\mathbb B^3)<\frac{10}{9}-\frac{1}{8}\ln\left(\frac{25}{9}\right)
\approx 0.9834<1.
$$ 
Thus, the lemma is proved.
\end{proof}

\subsection{Proof of Lemma~\ref{balls}}
First, given a small number $r>0$ we describe a construction of  $M(r)$ of disjoint balls of radius $2r$ near a unit sphere $\partial\mathbb B^{n+1}$ such that
\begin{equation}
\label{m:est}
M(r)\geqslant\alpha_n \omega_n^{-1}r^{-n}
\end{equation}
for some positive constant $\alpha_n>0$. Denote by $S_{1-4r}$ a sphere of radius $(1-4r)$ centred at the origin, where $0<r<1/8$. Choose a maximal $4r$-separated with respect to the Euclidean distance collection of points $x_1,\ldots,x_M$ on $S_{1-4r}$. Note the balls $B_{2r}(x_i)$ are disjoint, and the number $M$ of balls is at most 
$$
\mathit{Vol}(S_{1-4r})\backslash \mathit{Vol}(S_{1-4r}\cap B_{2r}(x)),
$$
where $x\in S_{1-4r}$. Thus, we can define the maximal number $M(r)$ of points in such a $4r$-separated sets, and assume that $M=M(r)$. Note also that the balls $B_{2r}(x_i)$, where $i=1,\ldots, M$, lies in the annulus
$$
\{x\in\mathbb B^{n+1}: 1-6r<\abs{x}<1-2r\}.
$$
To prove inequality~\eqref{m:est}, note that
$$
\frac{1}{(4r)^n}\mathit{Vol}(S_{1-4r}\cap B_{4r}(x))\longrightarrow \omega_n,
$$
as $r\to 0+$, uniformly in $x\in S_{1-4r}$, and thus, there exists $0<\rho_n<1/8$ such that 
$$
\mathit{Vol}(S_{1-4r}\cap B_{4r}(x))<\omega_n 2^{2n+1}r^n
$$
for all $0<r<\rho_n$ and all $x\in S_{1-4r}$. Thus, we obtain
$$
\mathit{Vol}(S_{1/2})<\mathit{Vol}(S_{1-4r})\leqslant\sum_i\mathit{Vol}(S_{1-4r}\cap B_{4r}(x))\leqslant M(r)\omega_n 2^{2n+1}r^n
$$
for all $0<r<\rho_n$, and re-arranging, arrive at inequality~\eqref{m:est}.

Now we choose a positive integer $k$ such that $k\alpha_n>\upsilon$, and set $C$ to be $4k-1$. Further, choose $\delta$ such that
$$
0<\delta<\min\left\{\frac{1}{C}, \frac{\rho_n}{4k+4}\right\}.
$$
Applying the argument above, for any $0<r<\delta$ we can find $M(r)$ points on each sphere
$$
S_{1-(4j+4)r},\qquad\text{where}\quad j=0,1,\ldots,k-1,
$$
that are $4r$-separated. Since the distance between any two such spheres is at least $4r$, the balls $B_{2r}(x_i)$ centred at different spheres are disjoint. Thus, in total we have $kM(r)$ disjoint balls of radius $2r$, centred at these spheres, and contained in the annulus
$$
\{x\in\mathbb B^{n+1}:1-Cr<\abs{x}<1\}.
$$
Finally, let $N$ be the integer part of $\upsilon\omega_n^{-1}r^{-n}$, that is the integer such that
\begin{equation}
\label{ip}
N\leqslant\upsilon \omega_n^{-1}r^{-n}<N+1.
\end{equation}
By the choice of $k$ together with relation~\eqref{m:est}, we obtain
$$
\upsilon\omega_n^{-1} r^{-n}<k\alpha_n\omega_n^{-1} r^{-n}\leqslant kM(r).
$$
These inequalities show that among $kM(r)$ disjoint balls constructed above we may choose $N=N(r)$ balls.
Besides, by inequalities~\eqref{ip}, we obtain
$$
0<\upsilon-\omega_nN(r)r^n<\omega_nr^n,
$$
and conclude that $\omega_nN(r)r^n$ converges to $\upsilon$ as $r\to 0+$.



{\small
\begin{thebibliography}{99}
\addcontentsline{toc}{section}{References}

\bibitem{Al72} Allard,~W.~K. {\em On the first variation of a varifold.} Ann. of Math. (2) {\bf 95} (1972), 417--491.

\bibitem{Cheng76} Cheng,~S.~Y. {\em Eigenfunctions and nodal sets.} Comment. Math. Helv. {\bf 51} (1976), 43--55.

\bibitem{CM11} Colding,~T., Minicozzi II,~W. {\it A course in minimal surfaces.} Grad. Stud. Math., 121. American Mathematical Society, Providence, RI, 2011. xii+313 pp.

\bibitem{DF88} Donnelly,~H., Fefferman,~C. {\em Nodal sets of eigenfunctions on Riemannian manifolds.} Invent. Math. {\bf 93} (1988) 161--183.

\bibitem{DP69} Du Plessis,~N. {\em Runge's theorem for harmonic functions.} J. London Math. Soc. (2) {\bf 1} (1969), 404--408.

\bibitem{G95} Gardiner,~S.~J. {\em Harmonic approximation.} London Math. Soc. Lecture Note Ser., 221. Cambridge University Press, Cambridge, 1995. xiv+132 pp.

\bibitem{GT} Gilbarg,~D., Trudinger,~N.~S. {\em Elliptic partial differential equations of second order.} Reprint of the 1998 edition. Springer-Verlag, Berlin, 2001. xiv+517 pp.

\bibitem{Han07} Han,~Q. {\em Nodal sets of harmonic functions.} Pure Appl. Math. Q. {\bf 3} (2007), 647--688.

\bibitem{HHoNa99} Hardt,~R., Hoffmann-Ostenhof,~M., Hoffmann-Ostenhof,~T., Nadirashvili,~N. {\em Critical sets of solutions to elliptic equations.} J. Differential Geom. {\bf 51} (1999), 359--373.

\bibitem{Hi76} Hirsch,~M.~W. {\em Differential topology.} Graduate Texts in Mathematics, No. 33. Springer-Verlag, New York-Heidelberg, 1976. x+221 pp.

\bibitem{HoNa95} Hoffmann-Ostenhof,~M., Hoffmann-Ostenhof,~T., Nadirashvili,~N. {\em Interior H\"older estimates for solutions of Schrodinger equations and the regularity of nodal sets.} Comm. PDE {\bf 20} (1995), 1241--1273.

\bibitem{FJ} John,~F. {\em Partial Differential Equations.} Springer-Verlag, New York, 1991, x+249 pp.

\bibitem{Ko14} Kokarev,~G. {\em On multiplicity bounds for Schr\"odinger eigenvalues on Riemannian surfaces.}  Anal. PDE {\bf 7} (2014), 1397--1420.

\bibitem{Lo18} Logunov,~A. {\it Nodal sets of Laplace eigenfunctions: proof of Nadirashvili's conjecture and of the lower bound in Yau's conjecture.} Ann. of Math. (2) {\bf 187} (2018), 241--262.

\bibitem{LM} Logunov,~A., Malinnikova,~E. {\em Review of Yau's conjecture on zero sets of Laplace eigenfunctions.} Current developments in mathematics 2018, 179--212. International Press, Somerville, MA, 2020.

\bibitem{LPS} Logunov,~A., Lakshmi Priya,~M.~E, Sartori,~A. {\em Almost sharp lower bound for the nodal volume of harmonic functions.} Comm. Pure Appl. Math. {\bf 77} (2024), 4328--4389.

\bibitem{Na98} Nadirashvili,~N. {\em Geometry of nodal sets and multiplicity of eigenvalues.} Current developments in mathematics 1997, 231--235. International Press, Somerville, MA, 1998.

\bibitem{LS} Simon,~L. {\it Lectures on Geometric Measure Theory.} Proc. Centre Math. Anal. Austral. Nat. Univ., {3}. Australian National University, Centre for Mathematical Analysis, Canberra, 1983, vii+272 pp.

\bibitem{MS} Simonnet,~M. {\em Measures and probabilities.} Universitext, Springer-Verlag, New York, 1996, xiv+510 pp.

\end{thebibliography}
}
\end{document}